\documentclass[10pt]{amsart}
\usepackage[utf8x]{inputenc}
\usepackage{amsmath}
\usepackage{amssymb}
\usepackage{graphicx}
\usepackage{amsfonts}
\usepackage{mathpazo}
\usepackage{color}
\usepackage[hidelinks,hypertexnames=false]{hyperref}
\usepackage{enumitem}
\usepackage{microtype}
\hypersetup{pdftitle={The rational case of the Franks--Misiurewicz conjecture},
pdfauthor={Xiao-Chuan Liu}}

\newtheorem{theorem}{Theorem}
\newtheorem*{lemma*}{Claim}
\newtheorem{lemma}[theorem]{Lemma}
\newtheorem{corollary}[theorem]{Corollary}

\newtheorem{proposition}[theorem]{Proposition}

\theoremstyle{definition}
\newtheorem{construction}[theorem]{Construction}

\numberwithin{theorem}{section}
\numberwithin{equation}{section}
\definecolor{turquoise}{cmyk}{0.65,0,0.1,0.1}
\definecolor{purple}{rgb}{0.65,0,0.65}
\definecolor{green}{rgb}{0, 0.5, 0}
\definecolor{blue}{rgb}{0, 0, 1}
\definecolor{orange}{rgb}{0.8, 0.6, 0.2}
\definecolor{red}{rgb}{0.8, 0.2, 0.2}
\definecolor{brown}{rgb}{0.5, 0.16, 0.16}

\newcommand{\T}{\mathbb T}
\newcommand{\R}{\mathbb R}
\newcommand{\Z}{\mathbb Z}
\newcommand{\Q}{\mathbb Q}

\newcommand{\pr}{\operatorname{pr}}
\newcommand{\Id}{\operatorname{Id}}

\newcommand{\wt}{\widetilde}
\newcommand{\wh}{\widehat}

\title[Rotation segments of rational slope]{The rational case of the Franks--Misiurewicz conjecture}
\author{Xiao-Chuan Liu}
\address{Departamento de Matem\'atica, Universidade Federal de Pernambuco,
Recife, PE, Brazil}
\email{xiaochuan.liu@ufpe.br}
\date{}

\begin{document}

\begin{abstract}
We prove the remaining case of the Franks--Misiurewicz conjecture:
if the rotation set of a lift of a two-torus homeomorphism homotopic
to the identity is a non-degenerate line segment of rational slope,
then it contains a rational point.
\end{abstract}

\maketitle

\section{Introduction}

We work on the two-torus $\T^2=\R^2/\Z^2$. Let $f:\T^2\to\T^2$ be
a homeomorphism homotopic to the identity. Fix a lift $\wt f:\R^2\to\R^2$
of $f$. For $z\in\T^2$ write
$A_n(\wt f,z)=(\wt f^n(\wt z)-\wt z)/n$, where $\wt z$ is any lift
of $z$. These averages are independent of the lift of $z$ since
$\wt f$ commutes with integer translations. The rotation set
$\rho(\wt f)$ consists of all limits of $A_{n_i}(\wt f,z_i)$ as
$n_i\to\infty$. The point $z_i$ may vary with $i$.
By Misiurewicz and Ziemian \cite{MZ89}, $\rho(\wt f)$ is compact
and convex. If the rotation set has empty interior, it is either a singleton
or a non-degenerate line segment. Every singleton is the rotation
set of a translation, so the question is which line segments can occur. In 1990, Franks and
Misiurewicz \cite{FM90} classified the rotation sets of continuous
flows on the two-torus. They conjectured that any rotation set of
a torus homeomorphism contained in a line is a rational translate
of one of the sets in their classification. For a non-degenerate
segment, this gives two assertions. If the slope is rational,
the segment contains a rational point. If the slope is irrational,
one endpoint is rational. We regard the vertical direction as a
direction of rational slope. The conjecture has been an important problem
in the topological dynamics of surfaces, particularly in torus rotation
theory. In this paper, we prove the first assertion.

\begin{theorem}\label{thm:main}
Let $f$ be a homeomorphism of $\T^2$ homotopic to the identity and
let $\wt f$ be a lift of $f$. If $\rho(\wt f)$ is a non-degenerate
line segment of rational slope, then it contains a rational point.
\end{theorem}

It suffices to consider vertical segments. A matrix
$A\in\mathrm{SL}(2,\Z)$ sends any given rational direction to the
vertical, and $\rho(A\wt f A^{-1})=A\rho(\wt f)$. For integers
$p,q$ with $q>0$, every segment $\{p/q\}\times[a,b]$ occurs.
Take a continuous function $\varphi$ of period one with range
$[a,b]$ and put $\wt f(x,y)=(x+p/q,y+\varphi(qx))$.
Since $q(x+p/q)=qx+p$, the vertical displacement is constant
along each orbit and the rotation set is $\{p/q\}\times[a,b]$.
A non-degenerate vertical segment contains a rational point if
and only if its first coordinate is rational. It remains to exclude
\begin{equation}\label{eq:segment}
 \rho(\wt f)=\{\alpha\}\times[a,b],\qquad \alpha\notin\Q,\quad a<b.
\end{equation}

Kwapisz \cite[Theorem 1.1]{Kwapisz02} stated that \eqref{eq:segment}
cannot occur for $C^1$ diffeomorphisms and later pointed out an error
in the proof.
Koropecki, Passeggi and Sambarino
\cite[Theorem 1]{KoropeckiPasseggiSambarino2021} proved that every
extension of an irrational circle rotation has a single rotation
vector. Together with Kocsard's work this excludes \eqref{eq:segment}
for minimal homeomorphisms \cite[Theorem B]{KocMin}. Passeggi and
Sambarino \cite{PS18} excluded \eqref{eq:segment} when the horizontal
displacement after $n$ iterates differs from $n\alpha$ by a
uniformly bounded amount.
Our proof uses none of these results. In particular, we need no
bounded deviation theorem. The uniform $o(n)$ estimate for the
horizontal deviations follows from \eqref{eq:segment} by the
definition of the rotation set.

The conjecture is false in general for rotation segments of
irrational slope. Avila \cite{WMAvila2013} announced a smooth
minimal counterexample. However, Le Calvez and Tal
\cite[Theorem C]{LeCalvezTal2018Forcing} proved, using their forcing
theory, that such a segment cannot contain a rational point in
its relative interior.
Avila and Liu \cite[Theorem 1.1]{WMAvilaLiu} give two smooth minimal
examples with rotation segments on lines of irrational slope
disjoint from $\Q^2$. One example preserves Lebesgue area and is
weakly mixing with respect to it.

The next corollary shows that these examples illustrate the only
way the irrational-slope assertion can fail: the entire line
containing the rotation segment must be disjoint from $\Q^2$.

\begin{corollary}
Let $f$ be a homeomorphism of $\T^2$ homotopic to the identity
and let $\wt f$ be a lift of $f$. If $\rho(\wt f)$ is a non-degenerate
line segment disjoint from $\Q^2$, then the line containing it is
disjoint from $\Q^2$.
\end{corollary}

\begin{proof}
Suppose that the line contains $r\in\Q^2$. We first move $r$ to
the origin. For an integer $q\ge1$ with $qr\in\Z^2$, the rotation set of
$\wt f^q-qr$ is $q(\rho(\wt f)-r)$. Indeed, omitting fewer than $q$
iterates changes the displacement by a bounded amount. By
Theorem~\ref{thm:main} the new segment lies on a line $y=\beta x$
with $\beta\notin\Q$. It misses the origin, so $|x|$ is bounded away
from zero on the segment.
We send this segment to a vertical one by the projective map
$(x,y)\mapsto(y/x,1/x)$. The cyclic permutation
$(X,Y,Z)\mapsto(Y,Z,X)$ of the homogeneous coordinates has
determinant one, and the image of the segment is bounded.
The result of B\'eguin, Crovisier and Le Roux
\cite{FMOriginalProjective} then shows that the image is a rotation
set (see also Kwapisz \cite[Section 2]{Kwapisz02} for the
suspension-flow argument in the $C^1$ case). It is a
non-degenerate vertical segment with first coordinate $\beta$,
contrary to Theorem~\ref{thm:main}.
\end{proof}

We outline the proof of Theorem~\ref{thm:main}. Suppose the
rotation set is a non-degenerate vertical segment over an
irrational number $\alpha$. Choose an ergodic measure for each
endpoint and follow a typical orbit for each measure. The two
orbits have the same average horizontal motion, but they separate
vertically. We follow their relative position throughout the isotopy.
The idea is akin to one in coarse geometry: we use an infinite
tree to keep a rough record of the two orbits' relative positions.
The relative path determines a
\emph{tree line}, defined in Section~\ref{sec:relative}. We assign an integer-valued
column index to the tree line. Keep the second
orbit fixed and move the starting point of the first orbit by
$j$ iterates. The change in the column index differs from
$-j\alpha$ by less than one.
We mark the return
times by the corresponding positions of the circle rotation by
$\alpha$ and obtain two compact sets with finite intersection.
Equidistribution forces each set to occupy more than half the
circle, which is impossible.

In Section~\ref{sec:relative} we define the relative path, construct
the dual graph of the lifted tiles and define the column index.
In Section~\ref{sec:proof} we use the same graph construction to
prove Proposition~\ref{prop:round}, which gives the estimate on
the column index needed for Theorem~\ref{thm:main}.

\noindent\textbf{Use of AI.} The author used ChatGPT to discuss parts of the proofs and revise
their exposition. The author takes responsibility for the
mathematical arguments and the final text.

\section{The relative position of two points}\label{sec:relative}

\subsection{Preliminaries}\label{subsec:preliminaries}

Write $\pi:\R^2\to\T^2$ for the covering projection and $\pr_i$
for the $i$th coordinate projection. For $z\in\T^2$ put
$\Delta_{\wt f}(z)=\wt f(\wt z)-\wt z$, where $\wt z$ is any lift of $z$.
This is independent of the lift because $\wt f$ commutes with integer
translations. The average $A_n(\wt f,z)$ is the mean of this displacement
along the first $n$ iterates of $z$, starting at $z$. Recall that
$\rho(\wt f)$ consists of all limits of $A_{n_i}(\wt f,z_i)$ as
$n_i\to\infty$, with $z_i$ allowed to vary. By Misiurewicz and
Ziemian \cite{MZ89}, this is also the set of vectors
$\int\Delta_{\wt f}\,d\nu$ as $\nu$ ranges over all $f$-invariant
probability measures. Moreover, each extreme point is realised by
an ergodic invariant probability measure.

We assume \eqref{eq:segment} throughout the proof. Then
$\pr_1(A_n(\wt f,z))$ converges uniformly in $z$ to $\alpha$ as
$n\to+\infty$. Indeed, if uniform convergence failed, a sequence of
arbitrarily long orbit segments would have horizontal averages
bounded away from $\alpha$. A limit of their vector averages would
belong to $\rho(\wt f)$ and have first coordinate different from
$\alpha$. The backward average at $z$ is the forward average at
$f^{-n}(z)$, so the same convergence holds in negative time.
Since $\alpha$ is irrational, $f$ has no periodic point.
The endpoints $(\alpha,a)$ and $(\alpha,b)$ of the segment are
extreme points. Thus we can choose ergodic invariant probability
measures $\mu_-$ and $\mu_+$ with these rotation vectors, respectively.

We also need some standard topological facts (see~\cite{FarbMargalit}).
A torus homeomorphism whose lift commutes with integer translations
is isotopic to the identity. A homeomorphism of the closed annulus
with a lift fixing both boundary lines pointwise is isotopic to the
identity relative to the boundary.

\begin{lemma}\label{lem:disjoint-curves}
Suppose that every vector in $\rho(\wt f)$ has the same first
coordinate $\alpha$, with $\alpha$ irrational. Then for every
positive integer $M$ there is a simple closed curve $C$ homotopic
to a vertical circle such that $C,fC,\ldots,f^M C$ are pairwise
disjoint.
\end{lemma}

\begin{proof}
We include the proof for completeness (see also~\cite[Theorem B.1]{BCLP04}).
To find $C$, put $d=\min_{1\le i\le M}\operatorname{dist}(i\alpha,\Z)$.
This is positive because $\alpha$ is irrational. We seek a smooth
function $u$ such that $u-\pr_1$ is periodic and
$|u(\wt f z)-u(z)-\alpha|<d/(3M)$. The function
$z\mapsto L^{-1}\sum_{i=0}^{L-1}\pr_1(\wt f^i z)$ has increment
$\pr_1(A_L(\wt f,\pi z))$ under $\wt f$, by telescoping. For large
$L$ this increment differs from $\alpha$ by less than $d/(6M)$,
by uniform convergence. Approximating its periodic part by a smooth
function within $d/(12M)$ gives the required $u$.

On the cylinder $\R\times(\R/\Z)$, $u$ tends to opposite infinities
at the two ends. Choose a regular value $t$ by Sard's theorem.
The level $u=t$ is a finite union of circles and separates the ends.
At least one circle is essential, since finitely many disjoint
contractible circles cannot separate the ends. Its horizontal integer
translates lie on distinct levels. It therefore projects to a simple
closed curve $C$ homotopic to a vertical circle. On $f^i C$ the value
of $u$ modulo one is within $d/3$ of $t+i\alpha$ for $0\le i\le M$.
These intervals are disjoint by the choice of $d$, so the curves
are pairwise disjoint.
\end{proof}

\subsection{Relative paths and auxiliary lemmas}\label{subsec:relative-paths}

We work on $\T^2\times\T^2$. A pair $(x,y)$ gives the starting
points of the two orbits we compare. The map $f\times\Id$ sends
$(x,y)$ to $(f(x),y)$, and $\Id\times f$ sends it to $(x,f(y))$.
The product measure $\mu=\mu_-\times\mu_+$ is invariant under both
maps. We use the invariance of $\mu$ under $f\times f$, but do not
assume that $f\times f$ is ergodic with respect to $\mu$.
Put $\delta=b-a$.

To follow the orbits between integer times, choose an isotopy
$I=(f_s)_{s\in[0,1]}$ from $\Id$ to $f$ and its lift
$\wt I=(\wt f_s)_{s\in[0,1]}$ so that $\wt f_0=\Id$ and
$\wt f_1=\wt f$.
Let $\wt x,\wt y$ be lifts of $x,y$ to $\R^2$. For each $t\in\R$,
write $t=n+s$ with $n\in\Z$ and $0\le s<1$, and set
$\wt x(t)=\wt f_s(\wt f^n(\wt x))$. In particular,
$\wt x(n)=\wt f^n(\wt x)$ at integer times. The path is continuous
because $\wt f_1=\wt f$, so each step ends where the next begins.
Define $\wt y(t)$ in the same way. Starting at $\wt x(j)$, for
$j\in\Z$, gives the path $t\mapsto\wt x(t+j)$.

By the ergodic theorem on $\T^2$, the vertical rotation number
in both time directions is $a$ for $\mu_-$-almost every $x$ and
$b$ for $\mu_+$-almost every $y$. Thus both conclusions hold for
$\mu$-almost every pair $(x,y)$. For such a pair define
$\gamma(t)=\wt y(t)-\wt x(t)$, and write $\gamma_2(t)$ for its
second coordinate. Then
\begin{equation}\label{eq:path}
 \gamma_2(t)=\delta t+o(|t|)\qquad\text{as }t\to\pm\infty.
\end{equation}
At integer times this follows from the two vertical rotation numbers.
Between successive integer times the displacement of each point
is bounded, so the same estimate holds for real times. Since $a<b$,
the orbits of $x$ and $y$ are disjoint. Each $\wt f_s$ commutes with
integer translations, so $\gamma(t)\notin\Z^2$ for all $t$.
We therefore remove $0$ from the torus and regard $\pi\circ\gamma$
as a path in $\T^2\setminus\{0\}$. We describe the following
construction.

\begin{construction}[Dual graph of the lifted tiles]\label{con:dual-tiles}
Start with the square grid in $\R^2$ whose vertices are $\Z^2$.
Remove the vertices to obtain $P_0=\R^2\setminus\Z^2$. Its quotient
$S=P_0/\Z^2$ is the torus punctured at $0$. Let $\wt S\to P_0$ be
the universal covering of $P_0$. Its composition with the quotient
map $P_0\to S$ is the universal covering of $S$.
A \emph{tile} is a lift to $\wt S$ of a closed rectangle of the
grid with its corners removed. The dual graph $T$ has one vertex for each lifted
tile in $\wt S$ and one edge for each side shared by two lifted tiles.
Each edge joins the vertices corresponding to the two tiles that share
that side. The lifted tiles are locally finite: a sufficiently small
evenly covered disc in $P_0$ meets at most two grid rectangles,
and each lift of the disc meets only the corresponding lifted tiles.
Thus a compact path segment meets only finitely many tiles.

The graph $T$ is an infinite $4$-regular tree. Each lifted tile has
one neighbour across each of its four sides. These neighbours project
to four different rectangles in $P_0$, so each vertex has degree four.
To prove that $T$ is a tree, draw the two midlines of each lifted tile.
Across a shared side, the two midlines perpendicular to the side meet
at its midpoint. The union of all the midlines realises $T$
in $\wt S$.
The two midlines divide each tile into four quarters. In each quarter,
slide each point away from the missing corner along a ray until it
reaches a midline. Points already on a midline stay fixed. On a shared
side, both tiles move each point linearly to the same midpoint.
The motions therefore agree and give a deformation retraction of
$\wt S$ onto $T$. Since $\wt S$ is connected and simply connected,
so is $T$. Thus $T$ is a tree, and it is infinite because a finite
tree cannot have degree four at every vertex. The same argument
works for rectangular tiles.
\end{construction}

Project a lifted tile to its rectangle in $P_0$. The tile's
\emph{column} is the open interval of $x$-coordinates in the interior
of that rectangle.
The tile's \emph{row} is the open interval of $y$-coordinates in the
interior of the same rectangle. A tile in row $(k,k+1)$ has height $k+1/2$.
A point on a shared side belongs to both tiles. 
We say that a path in $\wt S$ \emph{meets} a column if it meets at
least one tile in that column.

The vertices corresponding to the tiles met by a path in $\wt S$
induce a subtree of $T$. To see this, take a subpath joining points
in two tiles and apply the retraction of Construction~\ref{con:dual-tiles}.
The retraction preserves each tile, so we can join the retracted
endpoints to the centres of their tiles along the tile midlines.
The resulting path in $T$ contains the unique simple path between
the two centres. Each intermediate vertex lies on the retracted
subpath. Since the retraction reaches a tile's centre only from
within that tile, the original subpath meets every intervening tile.

A \emph{ray} in $T$ is a one-way infinite simple path. An \emph{end}
of $T$ is an equivalence class of rays, where two rays are equivalent
if they coincide after deleting finitely many initial vertices from each.
Consider a path in $P_0$ defined for all real times. Suppose its second
coordinate tends to $+\infty$ as $t\to+\infty$ and to $-\infty$ as
$t\to-\infty$. Lift the path to $\wt S$. Any finite ball in $T$
corresponds to tiles of bounded height. For all sufficiently large
positive times, the vertices of the tiles met lie in a single component
outside the ball: they avoid the ball and induce a subtree. As the radius grows with the centre fixed, these nested
components determine an end. The subtree contains a ray to that end:
the simple paths from any of its vertices to vertices met at later
times agree on longer and longer initial parts. The same argument applies to negative times. The two
ends are distinct because, for large $|t|$, the two subtrees lie in
disjoint sets of rows.

The two ends are joined by a unique tree line in $T$, that is,
a two-way infinite simple path. We orient it towards the end
determined by positive time. The subtree induced by the tiles met
by the lifted path contains a ray to each end and hence contains
the tree line. Thus the lifted path meets the tile corresponding to
each vertex of the tree line. We say that the tree line \emph{meets} a column
if one of its vertices corresponds to a tile in that column.

Recall that the lifts $\wt x$ and $\wt y$ define the path
$\gamma(t)=\wt y(t)-\wt x(t)$ in $P_0$. Choose a lift of $\gamma$
to $\wt S$. We denote the tree line in $T$ determined by this lifted
path by $\Lambda(\wt x,\wt y)$. We say that this tree line has the
\emph{one-column property} if it meets exactly one column.
Suppose that the tree line determined by $\gamma$ has the one-column
property. If $(m,m+1)$ is its unique column, we call its left
endpoint $m$ the \emph{column index} and write $m(\wt x,\wt y)=m$.
The index is undefined if the tree line meets more than one column.
The choice of lift of $\gamma$ to $\wt S$
does not affect the property or the index: a deck transformation
over $P_0$ sends each tile to a tile over the same square.
Replacing $\wt x,\wt y$ by $\wt x+u,\wt y+v$ for $u,v\in\Z^2$
translates $\gamma$ by $v-u$ and hence shifts the column index by
$\pr_1(v-u)$. Advancing both orbits by one iterate replaces
$\gamma(t)$ by $\gamma(t+1)$, which gives the same tree line if we shift
the lift by the same time. Thus, whenever the index is defined,
\begin{equation}\label{eq:deck}
 m(\wt x+u,\wt y+v)=m(\wt x,\wt y)+\pr_1(v)-\pr_1(u),\qquad
 m(\wt x(1),\wt y(1))=m(\wt x,\wt y).
\end{equation}

The set of pairs $(x,y)$ whose tree line has the one-column property is
Borel in $\T^2\times\T^2$. First, the domain on which we defined the
tree line is Borel: it consists of the pairs for which the vertical
averages of $x$ and $y$ tend to $a$ and $b$, respectively, in both
time directions. Each average at an integer time is continuous,
and convergence to a prescribed value is a countable Borel
condition. On this domain, choose the two starting lifts in the
plane locally and continuously. After choosing the lift of
$\gamma(0)$ to $\wt S$ in a local covering chart, the homotopy
lifting property gives continuous dependence of the lifted path
on the pair on each fixed compact time interval. For a fixed
vertex of $T$, test whether it belongs to
the simple path joining the vertices of two tiles containing the
lifted positions at $-n$ and $n$. For each $n$, the test is Borel:
take the union over the countably many eligible pairs of tiles,
using that the tiles are closed and the lifted positions are
continuous. The vertex is on the tree line exactly when the test holds
for all sufficiently large $n$. Indeed, for large $n$ the tiles
at $-n$ and $n$ lie in the components of the tree, with that
vertex removed, containing the negative and positive ends.
Those components are different exactly when the vertex is on the
tree line. Thus the tree line meets a given column if it contains one of
the countably many vertices in that column. Since the columns
are also countable, meeting exactly one column is a Borel condition.

The next lemma shows that, after conjugating $\wt f$, we can choose a
lifted isotopy whose horizontal displacement at time $s$ is uniformly
close to $s\alpha$.

\begin{lemma}\label{lem:chart}
Suppose that every vector in $\rho(\wt f)$ has the same first
coordinate $\alpha$, with $\alpha$ irrational. Then for every $\epsilon>0$ there are a homeomorphism $H$ of $\R^2$
commuting with integer translations and a lifted isotopy
$J=(J_s)_{s\in[0,1]}$ from $\Id$ to $H\wt fH^{-1}$ such that,
for every $z\in\R^2$ and $s\in[0,1]$,
\begin{equation}\label{eq:chart}
 |\pr_1(J_s(z)-z)-s\alpha|<\epsilon.
\end{equation}
\end{lemma}

\begin{proof}
Since $\alpha$ is irrational, we can choose $M$ so that the
successive gaps between the points $i\alpha$ modulo one, for
$0\le i<M$, are less than $\epsilon$. By
Lemma~\ref{lem:disjoint-curves}, take a simple closed curve $C$
homotopic to a vertical circle such that $C,fC,\ldots,f^M C$
are pairwise disjoint.

Let $c$ parametrise a lift of $C$, with $c(t+1)=c(t)+(0,1)$.
For $0\le i\le M$, $k\in\Z$ and $t\in\R$, prescribe $H$
on the lifts of these curves by
\begin{equation}\label{eq:lines}
 H\big(\wt f^i c(t)+(k,0)\big)=(i\alpha+k,t).
\end{equation}
We check that this prescription preserves the left-to-right order.
For two distinct lifts indexed by $(i,k)$ and $(i+r,k+\ell)$, the
map $G=\wt f^r+(\ell,0)$ sends the first lift to the second and
preserves the two ends of the vertical cylinder. If the second lift
lies to the right of the first, every positive iterate of the first lift
under $G$ lies to the right of the first lift. The first lift has
bounded horizontal projection, since it is invariant under vertical
integer translation. Thus the first coordinates of the forward
$G$-orbit of any point on this lift are bounded below. Since $G^n(z)=\wt f^{rn}(z)+(n\ell,0)$, its mean
horizontal displacement is $r\alpha+\ell$, by the horizontal
convergence in both time directions. Hence $r\alpha+\ell\ge0$, and the inequality
is strict because $\alpha$ is irrational and $(r,\ell)\ne(0,0)$.
Interchanging the two lifts gives the opposite inequality when the
second lies to the left. Thus the lifts have the left-to-right
order of the lines in \eqref{eq:lines}. On the torus this is
the cyclic order of $0,\alpha,\ldots,M\alpha$ modulo one.

We extend $H$ across each strip between adjacent lifts. The
quotient of the strip by vertical integer translation is a closed
annulus. In lifted product coordinates $(r,t)\in[0,1]\times\R$,
the prescribed boundary maps in the vertical coordinate are
increasing homeomorphisms $u_0,u_1$ commuting with translation by
one. At transverse coordinate $r$, use the vertical map
$(1-r)u_0+ru_1$ and interpolate the horizontal coordinate linearly
between the two prescribed values. Choose these extensions
periodically under horizontal integer translation. They agree on
the boundary lines, and the resulting $H$ commutes with integer
translations, so it projects to a torus homeomorphism isotopic to
the identity. The images by $H$ of the lifts of
$C,fC,\ldots,f^{M-1}C$ bound vertical strips of width less
than $\epsilon$, by the choice of $M$.

Write $R_t(z)=z+(t,0)$. By \eqref{eq:lines}, the conjugate
$H\wt fH^{-1}$ sends $(i\alpha+k,t)$ to $((i+1)\alpha+k,t)$
for $0\le i<M$ and $k\in\Z$. The case $i=M-1$ uses the
prescription on $f^M C$. Thus $K=R_{-\alpha}H\wt fH^{-1}$
fixes these boundary
lines pointwise and preserves each intervening strip. On each
quotient annulus, the twist number is the integer by which the
lift fixing one boundary line translates the other. Here the lift
is $K$, and it fixes both lines pointwise, so the twist number is
zero. The quotient map therefore admits an isotopy from the
identity relative to the boundary. Its lift starts at the identity
and ends at $K$, since both the endpoint lift and $K$ fix the
boundary lines pointwise. These
lifted isotopies agree on the boundary lines and extend
periodically to an isotopy $K_s$ that preserves each strip.
Set $J_s=R_{s\alpha}K_s$. This gives the required endpoints and
moves both boundaries of every strip horizontally by $s\alpha$.
If $z$ belongs to a strip, then $J_s(z)$ and $R_{s\alpha}(z)$ both
belong to the translated strip, including its boundary. Their
first coordinates differ by at most its width, which is less
than $\epsilon$. This gives \eqref{eq:chart}.
\end{proof}

The next lemma shows when a deformation of a path preserves
its two ends in $T$.

\begin{lemma}\label{lem:family}
Let $\{D_t\}_{t\in\R}$ be a continuous family of plane
homeomorphisms. Each $D_t$ is isotopic to the identity through
homeomorphisms that commute with integer translations and fix
$\Z^2$ pointwise. The displacement $D_t(v)-v$ is bounded uniformly
in $t$ and $v$. Let $\gamma:\R\to P_0$ be a path whose second
coordinate tends to $+\infty$ as $t\to+\infty$ and to $-\infty$
as $t\to-\infty$. For any continuous function $s:\R\to\R$,
the paths $\gamma(t)$ and $D_{s(t)}(\gamma(t))$ admit lifts
with the same ends in $T$.
\end{lemma}

\begin{proof}
By assumption, there is an isotopy from the identity to $D_0$.
For each $t$, it gives a path from $\gamma(t)$ to $D_0(\gamma(t))$.
From there, follow $r\mapsto D_{r s(t)}(\gamma(t))$ as $r$ goes
from $0$ to $1$. Together the two parts give a homotopy in $P_0$
from $\gamma(t)$ to $D_{s(t)}(\gamma(t))$. The change in height
is bounded independently of $t$. For the first part of the isotopy,
this follows from integer periodicity of the displacement and
compactness of the isotopy interval. For the second part of the isotopy,
it follows from the uniform bound on $D_t(v)-v$.

Lift the homotopy to $\wt S$, starting with a lift of $\gamma$.
Fix a finite ball $B$ in $T$. The tiles corresponding to its
vertices have bounded heights. Since the change in height along
the homotopy is uniformly bounded, there is a time $t_0$ such that,
for every $t\ge t_0$, the lifted path connecting the two positions
at time $t$ stays above all these tiles. The tiles it meets induce
a connected subtree of $T\setminus B$. In particular, the tiles
containing the two lifted positions belong to the same component
of $T\setminus B$. The lift of $\gamma$ eventually stays in the
component containing its positive end. The second lifted path
must therefore eventually stay in that component as well. Since
$B$ was arbitrary, the two paths have the same positive end.
For sufficiently negative times the connecting paths stay below
the tiles of $B$, so the negative ends also agree.
\end{proof}

Write $W=(0,1)\times\R$. The next lemma allows us to deform
certain paths into $W$ while avoiding $\Z^2$.

\begin{lemma}\label{lem:strip}
Let $g_s$ be an isotopy of the plane with $g_0=\Id$. Suppose
that each $g_s$ commutes with integer translations. Let
$u:\R^2\to\R^2$ be continuous and suppose that $u(z)-z$ and
$g_1(u(z))-g_1(z)$ belong to $W$ for every $z\in\R^2$.
Then for each $z$ the path
\begin{equation}\label{eq:strip}
 s\longmapsto g_s(u(z))-g_s(z)
\end{equation}
is homotopic in $P_0$, with endpoints fixed, to a path in $W$.
\end{lemma}

\begin{proof}
We close the path \eqref{eq:strip} to a loop using the same
base point in $W$ for every $z$. Join the base point to the
initial point by a straight segment and return from the final
point in the same way. Since the loops vary continuously and
$\R^2$ is connected, their based homotopy class is independent
of $z$. It suffices to represent
this class in both $U=P_0\cap\{\pr_1(v)<1\}$ and $V=P_0\cap\{\pr_1(v)>0\}$.
Indeed, $U\cap V=W$ is simply connected, so van Kampen's theorem
gives $\pi_1(P_0)=\pi_1(U)*\pi_1(V)$. The two factors have trivial
intersection.

For a representative in $U$, take a maximum point $z$ of the
periodic function $\pr_1(g_1(z)-z)$. Write $D_s(v)=g_s(z+v)-g_s(z)$.
Then $\pr_1(D_1(v))\le \pr_1(v)$ for every $v$. Join $u(z)-z$ by a
segment in $W$ to a point $v$ close to $0$. The images of this
segment under $D_s$ give a homotopy from \eqref{eq:strip} to the
concatenation of the segment, the path $D_s(v)$ and the image
segment under $D_1$ traversed backwards. The middle path stays
close to $0$ since $D_s(0)=0$ for all $s$. The last path lies in
$U$ by the inequality. All three paths avoid $\Z^2$ since each
$D_s$ fixes $\Z^2$ pointwise.
For a representative in $V$, take a minimum point instead. Then
$\pr_1(D_1(v))\ge \pr_1(v)$. A point $v$ of $W$ sufficiently close to
$(1,0)$ stays close to $(1,0)$ under every $D_s$. The same
homotopy gives a path in $V$. Thus the loop is null homotopic.
Removing the two segments to the base point proves the assertion.
\end{proof}

\section{The column index and the proof of the main theorem}\label{sec:proof}

We use the notation of Section~\ref{subsec:relative-paths}. The following
proposition is the key step. It shows that the tree line
associated with the relative path lies in a single column and
estimates how the column index changes when we advance one orbit.

\begin{proposition}\label{prop:round}
Assume \eqref{eq:segment} and let $\mu=\mu_-\times\mu_+$ be the
product of the ergodic endpoint measures chosen in
Section~\ref{sec:relative}. For $\mu$-almost every pair $(x,y)$ and any lifts $\wt x,\wt y$,
the tree line $\Lambda(\wt x(j),\wt y(k))$ lies in a single column
for every $j,k\in\Z$. Moreover, for every $j\in\Z$,
\begin{equation}\label{eq:round}
 |m(\wt x,\wt y)-m(\wt x(j),\wt y)-j\alpha|<1.
\end{equation}
\end{proposition}

Fix a nonzero integer $j$. We compare the tree line for the relative
path $\gamma(t)=\wt y(t)-\wt x(t)$ with the tree line for the relative
path $\wt y(t)-\wt x(t+j)$, where $t\in\R$. The second path is
obtained from $\gamma(t)$ by subtracting $\wt x(t+j)-\wt x(t)$
at each time. To compare
the two tree lines in one tree, we first construct a continuous family
of plane homeomorphisms $A_t$ that commute with integer translations.
We require $A_t$ to fix $0$ and send $\wt x(t+j)-\wt x(t)$ to
$(j\alpha,0)$ for every $t\in\R$. Write $j\alpha=\ell+\tau$ with
$\ell\in\Z$ and $0<\tau<1$.

We first construct, for every real $t$, a plane homeomorphism
$C_t$ that fixes $0$ and sends $\wt x(t+j)-\wt x(t)$ into the
strip $(\ell,0)+W$, where $W=(0,1)\times\R$. We apply
Lemma~\ref{lem:chart} with $(|j|+2)\epsilon<\min(\tau,1-\tau)$
to obtain the conjugacy $H$ and the lifted isotopy $J$ with
the bound \eqref{eq:chart}.
On each interval $[n,n+1)$ we use the same construction, with
$\wt x(n)$ as the starting point of that step. Write $t=n+s$,
where $n\in\Z$ and $0\le s<1$. A vector $v$ gives the plane
point $\wt x(t)+v$. We apply $J_sH\wt f_s^{-1}$ to this point
and to $\wt x(t)$. The second image is $J_sH\wt x(n)$, since
$\wt f_s^{-1}$ takes $\wt x(t)$ back to $\wt x(n)$. The difference
of the two images is the new relative position:
\begin{equation}
 C_t(v)=J_sH\wt f_s^{-1}\big(\wt x(t)+v\big)-J_sH\wt x(n).
 \notag
\end{equation}
In particular, $C_t$ fixes $0$ and commutes with integer
translations. To see that the maps vary continuously across
$n+1$, note that the composition $J_sH\wt f_s^{-1}$ is $H$
at both $s=0$ and $s=1$, since $J_1H=H\wt f$ and
$\wt f_1=\wt f$. Thus on both sides of $n+1$ the formula
tends to $H(\wt x(n+1)+v)-H\wt x(n+1)$.
We now locate the image of the marked point. For
$v=\wt x(t+j)-\wt x(t)$, the plane point $\wt x(t)+v$
is $\wt x(t+j)$. Since $j$ is an integer, $t+j=(n+j)+s$,
so $\wt f_s^{-1}$ takes this point back to $\wt x(n+j)$.
We subtract $(\ell,0)$ to test whether the image lies in
$(\ell,0)+W$:
\begin{equation}
 c_t=C_t\big(\wt x(t+j)-\wt x(t)\big)-(\ell,0)
     =J_sH\wt x(n+j)-J_sH\wt x(n)-(\ell,0).
 \notag
\end{equation}
By \eqref{eq:chart} at $s=1$, the horizontal difference between
$H\wt x(n+j)$ and $H\wt x(n)$ is within $|j|\epsilon$ of
$j\alpha$. For $j<0$ we use the forward steps from $n+j$ to $n$
and reverse the sign. Applying $J_s$ adds $s\alpha$ to each
horizontal coordinate, with error at most $\epsilon$ for each
point. The two $s\alpha$ terms cancel in the difference, so
$|\pr_1(c_t)-\tau|\le (|j|+2)\epsilon<\min(\tau,1-\tau)$.
This gives $c_t\in W$.

We now construct a plane homeomorphism $L_{c_t}$ that fixes $0$
and sends $c_t$ to $(\tau,0)$. For $c=(u,v)\in W$, let $L_c$ be the
composition of two piecewise affine homeomorphisms. The first changes
only the first coordinate, by the increasing piecewise affine map
sending $0,u,1$ to $0,\tau,1$ and extended by integer translations.
The second leaves the new first coordinate unchanged and adds to the
second coordinate a piecewise affine function of period one, with
values $0,-v,0$ at $0,\tau,1$. Thus $L_c$ sends $c$ to $(\tau,0)$
and fixes pointwise every vertical line whose first coordinate is an
integer. It commutes with integer translations and moves points
horizontally by at most $|u-\tau|$. The maps $A_t=L_{c_t}C_t$ depend
continuously on $t$ and satisfy
\begin{equation}\label{eq:marks}
 A_t(0)=0,\qquad A_t\big(\wt x(t+j)-\wt x(t)\big)=(j\alpha,0).
\end{equation}
For fixed $H,J$ there is a uniform bound on $A_t(v)-v$ for
all $\wt x,t,v$. Indeed, $C_t(v)-v$ is continuous and periodic
in $\wt x(n)$ and $v$, and $c_t$ is continuous and periodic
in $\wt x(n)$. In both cases $s$ ranges over $[0,1]$. This
bounds $C_t(v)-v$ and $c_t$, and the formula for $L_{c_t}$
then bounds $A_t(v)-v$.

Our first goal is to show that at least one of the two tree lines
determined by the relative paths $\gamma(t)=\wt y(t)-\wt x(t)$
and $\wt y(t)-\wt x(t+j)$ lies in a single column. We use the
single path $A_t(\gamma(t))$ in a grid that contains the column
boundaries for both tree lines.
Since the orbits of $x$ and $y$ are disjoint, both relative paths
avoid $\Z^2$. Thus, for every $t\in\R$, $\gamma(t)$ is not an
integer translate of either $0$ or $\wt x(t+j)-\wt x(t)$.
By \eqref{eq:marks} and commutation with integer translations,
$A_t$ maps the two sets of translates onto $\Z^2$ and
$(\tau,0)+\Z^2$, respectively. Since $A_t$ is injective,
$A_t(\gamma(t))$ avoids both sets. We work in
the plane with both sets of punctures removed, namely
$P=P_0\setminus((\tau,0)+\Z^2)$. Add the vertical lines with first
coordinate in $\tau+\Z$ to the square grid. This gives a grid
whose vertices are exactly the points removed from the plane
to form $P$. The rows do not change, and each square column
splits into two. By Construction~\ref{con:dual-tiles}, the lifted
rectangular tiles in the universal cover of $P$ give the finer
tree $T^*$. The original tree $T$ uses the square tiles in the
universal cover of $P_0$.

For fixed $j$ and lifted orbits, changing $H,J$ can change
$A_t(\gamma(t))$. The next lemma shows that it does not change
the tree line in the finer tree $T^*$, up to a deck transformation.
Lemma~\ref{lem:family} applies to the finer grid when the homotopy
fixes both puncture grids, since the tiles of a finite ball still
have bounded heights.

\begin{lemma}\label{lem:compare}
Fix $j\in\Z\setminus\{0\}$ and let $(x,y)$ have the prescribed
vertical rotation numbers in both time directions, so that
$\gamma$ satisfies \eqref{eq:path}. The path $\gamma_H(t)=A_t(\gamma(t))$ lies in $P$ and its second
coordinate is $\delta t+o(|t|)$ as $t\to\pm\infty$. For any two
choices of $H,J$ as above, the corresponding paths admit lifts
with the same oriented tree line in the finer tree $T^*$.
\end{lemma}

\begin{proof}
We first show that $\gamma_H$ escapes in opposite vertical directions
and determines a tree line in the finer tree $T^*$. The path avoids
both puncture grids, as shown above. For fixed $j,H,J$, the difference
$\pr_2(\gamma_H(t))-\gamma_2(t)$ is bounded uniformly for all $t\in\R$.
Thus \eqref{eq:path} gives $\pr_2(\gamma_H(t))=\delta t+o(|t|)$ as
$t\to\pm\infty$. By Construction~\ref{con:dual-tiles} and the argument
following it, the two tails of a lift determine distinct ends of the
finer tree $T^*$ and hence a tree line.

We now show that a second choice $H',J'$ gives the same two ends for
compatible lifts. Write $C'_t,A'_t,c'_t$ for the corresponding maps
and points. The map $D_t=A'_t A_t^{-1}$ sends the first normalised
path to the second at time $t$. By \eqref{eq:marks} it fixes both
puncture grids pointwise, and its displacement is uniformly bounded
by the sum of the displacement bounds for $A_t$ and $A'_t$.
To apply Lemma~\ref{lem:family} in the finer tree $T^*$, we must also
join each $D_t$ to the identity by an isotopy that fixes both puncture
grids and commutes with integer translations. It is enough to construct
such an isotopy for $D_0$, since the family $D_t$ already has these
two properties.

We first show that the motion of the second point from $c_0$ to $c'_0$
can be deformed to a straight segment in $W$ without crossing a puncture.
Lift an isotopy from the identity to the torus map induced by
$H'H^{-1}$, starting the lift $K_r$ at the identity. Put
$z=H\wt x$ and $R_r(v)=K_r(z+v)-K_r(z)$. The lift $K_1$
differs from $H'H^{-1}$ by an integer translation, which cancels
in the difference defining $R_1$. Thus $R_1=C'_0 C_0^{-1}$ and
$R_1(c_0)=c'_0$, since $z+c_0=H\wt x(j)-(\ell,0)$.
To apply Lemma~\ref{lem:strip}, define
$u(z)=H\wt f^{\,j}H^{-1}(z)-(\ell,0)$ for every $z\in\R^2$.
For $\wt x=H^{-1}(z)$, the differences $u(z)-z$ and
$K_1(u(z))-K_1(z)$ are $c_0$ and $c'_0$, respectively.
The estimate placing the marked points in $W$ applies to every
starting lift $\wt x$, so both differences lie in $W$ for every $z$.
By the lemma and the convexity of $W$, the path $r\mapsto R_r(c_0)$ is homotopic
in $P_0$, with endpoints fixed, to the segment
$d_r=(1-r)c_0+rc'_0$.

We modify $R_r$ so that $c_0$ follows $d_r$, without changing
$R_0$ or $R_1$. Write the homotopy as $F(r,u)$, with
$F(r,0)=R_r(c_0)$ and $F(r,1)=d_r$. Choose a radius less than
$1/4$ and less than half the distance from the image of $F$ to
$\Z^2$. Subdivide $0\le u\le1$ so that successive positions
$F(r,u)$ are uniformly close for all $r$. For a fixed $r$, move
each position to the next by adding the difference of the
positions times a smooth cut-off supported in the disc of this
radius about the first position and equal to one at the centre. Extend this correction by integer translations. With a
fine enough subdivision the added term has Lipschitz constant
less than one, so each correction is a homeomorphism fixing
$\Z^2$. The corrections depend continuously on $r$. At $r=0,1$,
the homotopy is constant in $u$, so all the corrections are
the identity there. Postcomposing $R_r$ with the corrections in
order gives an isotopy $\wh R_r$ with $\wh R_r(c_0)=d_r$.
Hence $L_{d_r}\wh R_r L_{c_0}^{-1}$ joins the identity to $D_0$
and fixes $0$ and $(\tau,0)$ throughout. Since the isotopy commutes
with integer translations, it fixes both puncture grids pointwise.

We now compare the two ends by a homotopy with uniformly bounded
vertical displacement. For each $t$, take the fixed isotopy from the
identity to $D_0$ and then follow $D_{rt}$ for $0\le r\le1$. Both
parts fix both puncture grids. The first part has uniformly bounded
displacement because its displacement is periodic in the plane
variable and its parameter interval is compact. The second part has
uniformly bounded displacement by the bound for the family $D_t$.
Applying this homotopy to $\gamma_H(t)$ therefore meets the hypotheses
of Lemma~\ref{lem:family} in the finer tree $T^*$. With compatible lifts,
the two paths have the same positive and negative ends and hence
determine the same oriented tree line.
\end{proof}

A deck transformation over $P$ preserves each projected tile.
Replacing $\wt x,\wt y$ by $\wt x+u,\wt y+v$, for $u,v\in\Z^2$,
translates the projected tiles by $v-u$: $C_t$ is unchanged
and $A_t$ commutes with integer translations.

\begin{lemma}\label{lem:two}
Assume \eqref{eq:segment} and fix $j\in\Z\setminus\{0\}$. For
$\mu$-almost every pair $(x,y)$, the tree line determined by
$\gamma_H$ in the finer tree $T^*$ meets at most two consecutive columns.
\end{lemma}

\begin{proof}
We first fix a positive-measure set of pairs that give a three-column
subpath in a fixed height range relative to $\gamma_2(0)$.
Suppose the assertion fails. Since adjacent tiles lie in the
same column or in neighbouring columns, the tree line meets at least
three columns on a set of positive measure. Start with one
choice of $H,J$. We locate a finite subpath meeting three columns
by using the height of the original path $\gamma$. For positive integers $R,h$ with
$\delta h>4R$, let $E$ consist of the pairs for which such a
subpath has all its tile heights within $R$ of $\gamma_2(0)$ and
$(\gamma_2(t)-\gamma_2(0))/t\ge\delta/2$ for all $|t|\ge h$.
These conditions are independent of the lifts, since the tile
heights and $\gamma_2$ shift by the same integer. The set $E$ is
measurable. For the subpath condition, range over the countably many
finite segments of the finer tree $T^*$ and test whether each vertex
of a segment lies on the tree line and has the required height.
For the inequality in $t$, it suffices to test rational times by
continuity.
For each pair where the assertion fails, some finite subpath
meets three columns. We can first choose $R$ for this subpath
and then $h$ by \eqref{eq:path}. By countability we can fix
$R,h$ with $\mu(E)>0$. Lemma~\ref{lem:compare} ensures that
changing $H$ and $J$ does not change the projected tiles of the
tree line. We may therefore hold $E$ fixed while improving the
horizontal estimate for the transformed path.

We want to bound the number of visits to $E$ at the times
$0,h,2h,\ldots$. With $E,R,h$ fixed, choose a positive integer $N$ with $h/N<\mu(E)$.
Only then choose coordinates in which $\gamma_H$ meets at most two
fine columns in any block of $N$ steps. Take $H,J$ as in
Lemma~\ref{lem:chart} with
$(4N+2|j|+4)\epsilon<\min(\tau,1-\tau)$. At $t=n+s$ the path
before applying $L_{c_t}$ is $J_s H\wt y(n)-J_s H\wt x(n)$.
For $i\in\Z$ and $i\le t\le i+N$, the horizontal displacement
of each point from $i$ to $t$ differs from $(t-i)\alpha$ by at
most $N\epsilon$ by \eqref{eq:chart}. This includes the last partial step. In the difference between
the two orbit positions, the terms $(t-i)\alpha$ cancel. We
compare both times with $i$ and include the horizontal changes
from $L_{c_t}$ and $L_{c_{t'}}$. For every $i\in\Z$ this gives
\begin{equation}\label{eq:block}
 \sup_{t,t'\in[i,i+N]}|\pr_1(\gamma_H(t)-\gamma_H(t'))|
 \le 4N\epsilon+2(|j|+2)\epsilon<\min(\tau,1-\tau).
\end{equation}
To meet three columns the path would have to traverse the full
width of the middle one, which is at least $\min(\tau,1-\tau)$.
This proves the desired bound even if the path touches a side.

We use \eqref{eq:block} to distinguish the blocks that meet the
first tiles of disjoint three-column subpaths. Order two such
subpaths along the oriented tree line in $T^*$, and write $u,v$
and $u',v'$ for their first and last vertices, respectively.
If one block met the tiles at $u$ and $u'$, the lifted path during
that block would meet every tile on the tree segment from $u$
to $u'$, in either order of the two meeting times. This segment
contains the first subpath, from $u$ to $v$. The block would
therefore meet three columns, contrary to \eqref{eq:block}.

\par\smallskip
\noindent\makebox[\linewidth][c]{%
\setlength{\unitlength}{0.85mm}%
\begin{picture}(118,17)
\put(4,6){\vector(1,0){108}}
\linethickness{1.2pt}
\put(21,6){\line(1,0){24}}
\put(68,6){\line(1,0){24}}
\linethickness{0.4pt}
\put(21,6){\circle*{1.6}}\put(45,6){\circle*{1.6}}
\put(68,6){\circle*{1.6}}\put(92,6){\circle*{1.6}}
\put(21,8){\line(0,1){3}}\put(21,11){\line(1,0){47}}
\put(68,8){\line(0,1){3}}
\put(44.5,14.5){\makebox(0,0){\small Path joining the first vertices}}
\put(21,2.7){\makebox(0,0){$u$}}
\put(45,2.7){\makebox(0,0){$v$}}
\put(68,2.7){\makebox(0,0){$u'$}}
\put(92,2.7){\makebox(0,0){$v'$}}
\end{picture}}\par\smallskip
We next show that for every pair in $E$ the lifted path meets all
the tiles of a three-column subpath in the height range defining
$E$ within a common time interval. For the chosen $H$ and $J$, the bound on $A_t(v)-v$ gives a constant $B$ such that
$|\pr_2(\gamma_H(t))-\gamma_2(t)|\le B$ for all pairs and all $t$.
Take an integer $L\ge h$ with $\delta L/2>B+R+1/2$. For $|t|\ge L$
we have $|\pr_2(\gamma_H(t))-\gamma_2(0)|\ge\delta |t|/2-B>R+1/2$.
Each tile extends half a unit above and below its height. Thus
the path misses all tiles of the subpath for $|t|\ge L$.
By Lemma~\ref{lem:compare} we can lift $\gamma_H$ so that its tree line
is the one used to define $E$. Since the lift meets every tile of
this tree line, it meets every tile of the subpath during $[-L,L]$.
Here $L$ is chosen after $N$ and the new coordinates. It is uniform
over $E$.

To count the visits to $E$, we put their witness segments on one
lifted tree line. Take the times $i=0,h,\ldots,(q-1)h$. For
$(f^ix,f^iy)$ use the starting lifts $\wt x(i),\wt y(i)$, so
the trajectories are $t\mapsto\wt x(t+i)$ and $t\mapsto\wt y(t+i)$.
Since $i$ is an integer, the parameter $s$ in $t=n+s$ is unchanged
and the construction uses $A_{t+i}$ in place of $A_t$. Thus, once
we fix a lift $\wt\gamma_H$, the lift for every visit is
$t\mapsto\wt\gamma_H(t+i)$. Shifting time does not change its ends,
so every witness segment belongs to the same tree line.

We show that the subpaths from different visits are disjoint. The
subpath from a visit at $i$ has all its tile heights within $R$ of
$\gamma_2(i)$. At two visits $i<i'$, the condition defining $E$ at
the earlier visit gives $\gamma_2(i')-\gamma_2(i)\ge\delta(i'-i)/2>2R$,
since $i'-i\ge h$. The height ranges are disjoint. Thus the subpaths
share no vertex, even if the intervals during which the lifted path
meets their tiles overlap.

We count the visits by assigning each to a block. Divide $[-L,qh+L]$
into blocks of length $N$, shortening the last one if necessary.
For the visit at $i$, the lifted path meets the tile of the first
vertex of its subpath during $[i-L,i+L]$. Assign the visit to a
block containing one such time. If two visits were assigned to the
same block, it would meet the first tiles of two disjoint subpaths,
which \eqref{eq:block} rules out by the argument above. Integrating and using
invariance of $\mu$ under $f\times f$ gives
\begin{equation}
 q\mu(E)=\int\sum_{r=0}^{q-1}\mathbf{1}_E(f^{rh}x,f^{rh}y)\,d\mu(x,y)
 \le\left\lceil\frac{qh+2L}{N}\right\rceil .
 \notag
\end{equation}
The chart and both lengths $N,L$ are fixed in this estimate.
Letting $q\to\infty$ gives $\mu(E)\le h/N$, contrary to the
choice of $N$.
\end{proof}

\begin{proof}[Proof of Proposition~\ref{prop:round}]
Fix $j\in\Z\setminus\{0\}$. We first show that, for $\mu$-almost every
pair $(x,y)$, at least one of the tree lines $\Lambda(\wt x,\wt y)$ and
$\Lambda(\wt x(j),\wt y)$ in the original tree $T$ lies in a single
column. The first is determined by the relative path
$\gamma(t)=\wt y(t)-\wt x(t)$, and the second by
$\wt y(t)-\wt x(t+j)$. We compare these two tree lines using the tree line determined
by $\gamma_H$ in the finer tree $T^*$.
Write $j\alpha=\ell+\tau$ as above.
For this fixed $j$, the finer tree $T^*$ is built using the puncture
grids $\Z^2$ and $(\tau,0)+\Z^2$. The path
$\gamma_H(t)=A_t(\gamma(t))$ also depends on $j$ and avoids both grids.
By Lemma~\ref{lem:compare}, the tree line it determines in the finer
tree $T^*$ is independent of $H$ and $J$, up to a deck transformation. We call the rectangular tiles associated with the finer tree $T^*$
\emph{fine tiles} and the square tiles associated with the original
tree $T$ \emph{coarse tiles}. We use two maps from $P$ to $P_0$: the inclusion and the translation
$v\mapsto v-(j\alpha,0)$. The inclusion leaves the first marked point
at $0$, and the translation sends the second marked point
$(j\alpha,0)$ to $0$.
For each map $P\to P_0$, compose with the covering projection
from the universal cover of $P$ onto $P$. The domain is simply
connected, so the composition lifts to the universal cover of
$P_0$. Each fine
tile maps into one coarse tile: its interior maps into the
interior of a coarse tile, and the sides follow by continuity.
Two fine tiles sharing a side map into the same coarse tile or
into two coarse tiles sharing a side. Thus each lifted map induces
a map from the finer tree $T^*$ to the original tree $T$. The induced map
sends vertices to vertices and each edge to a vertex or an edge.

For either lifted map, the image path determines a coarse tree line
in the original tree $T$: the two maps preserve the vertical coordinate,
so the positive and negative tails still escape in opposite vertical
directions. We show that the image of the fine tree line under the induced
tree map contains this coarse tree line. Choose vertices tending to the
positive end of the fine tree line and times when the lifted path meets
their tiles. These times tend to $+\infty$: only finitely many tiles meet
the path on any compact time interval, and the negative tail tends to the
other end. At the same times the image path meets the corresponding coarse
tiles. Their vertices in $T$ therefore tend to the positive end
of the coarse tree line. The same argument applies at the negative end. Since
the image of the fine tree line is connected and reaches both coarse ends,
it contains the coarse tree line joining them. We need only containment:
the image of the fine tree line can backtrack.

We now show that the paths $\gamma_H(t)=A_t(\gamma(t))$ and
$\gamma_H(t)-(j\alpha,0)$ in $P_0$ determine the tree lines
$\Lambda(\wt x,\wt y)$ and $\Lambda(\wt x(j),\wt y)$ in $T$,
respectively, up to deck transformations over $P_0$. The inclusion leaves $\gamma_H$ unchanged. For each $t$,
the following map sends the second relative position
$\wt y(t)-\wt x(t+j)$ to $A_t(\gamma(t))-(j\alpha,0)$:
\begin{equation}\label{eq:fill}
 v\longmapsto A_t\big(v+\wt x(t+j)-\wt x(t)\big)-(j\alpha,0).
\end{equation}
To apply Lemma~\ref{lem:family} to $A_t$ and to the map in
\eqref{eq:fill}, we check its hypotheses for both families.
By \eqref{eq:marks}, both maps fix $0$. They commute with integer
translations, so they fix $\Z^2$ pointwise. The displacement of $A_t$
is uniformly bounded. The map in \eqref{eq:fill} also has uniformly
bounded displacement: the initial translation is bounded because $j$
is fixed, and the final translation is by the fixed vector
$-(j\alpha,0)$. It remains to give an isotopy from the identity to
each map that fixes $\Z^2$ throughout. At $t=0$, each map descends
to a torus homeomorphism that acts trivially on the fundamental
group, since its lift commutes with integer translations. Hence
each torus homeomorphism is isotopic to the identity. Lift each isotopy from the identity. If $G_s$ is the lifted
isotopy, the maps $v\mapsto G_s(v)-G_s(0)$ fix $\Z^2$ pointwise.
At $s=1$ the subtraction removes the integer translation between
$G_1$ and the desired plane map at $t=0$. To reach the map at
time $t$, append the maps of the corresponding family at times
$st$ for $0\le s\le1$. Those maps already fix $\Z^2$.
Lemma~\ref{lem:family} now gives the same two ends in $T$ before and
after each change of coordinates, for compatible lifts. The two
coarse tree lines are therefore $\Lambda(\wt x,\wt y)$ and
$\Lambda(\wt x(j),\wt y)$, up to deck transformations over $P_0$.
Such transformations do not change the projected columns.

We now show that at least one of the tree lines $\Lambda(\wt x,\wt y)$
and $\Lambda(\wt x(j),\wt y)$ in $T$ lies in a single column of the
original grid. By Lemma~\ref{lem:two}, the tree
line determined by $\gamma_H$ in the finer tree $T^*$ meets at most
two consecutive fine columns for $\mu$-almost every pair. A fine
column has no integer wall in its interior, either before or after
translation by $-(j\alpha,0)$. If the tree line meets two fine columns,
the only possible integer wall between their tiles is their common
wall. If that wall is not at an integer, the two fine columns already
lie in the same coarse column. If it is at an integer, translation
by $-(j\alpha,0)$ moves it off the integer walls, so the two translated
fine columns lie in the same coarse column. Thus at least one of the
two induced maps sends the fine tree line into a single coarse column.
Its image contains the corresponding coarse tree line.

We now show that $\Lambda(\wt x,\wt y)$ lies in a single column
for $\mu$-almost every pair. On the full-measure Borel domain of
pairs with the prescribed vertical rotation numbers in both
directions, let $B$ consist of those $(x,y)$ for which
$\Lambda(\wt x,\wt y)$ meets more than one column.
If both $(x,y)$ and $(f^j x,y)$ belong to $B$, then both
$\Lambda(\wt x,\wt y)$ and $\Lambda(\wt x(j),\wt y)$ meet more than one
column. For each positive integer $j$, the preceding comparison
rules this out for $\mu$-almost every pair. The map $f\times\Id$
preserves $\mu$, so Poincar\'e recurrence gives $\mu(B)=0$: otherwise
almost every pair in $B$ would return to $B$ under some positive
iterate. Since shifting either coordinate preserves $\mu$, a countable
intersection over $j,k\in\Z$ gives the one-column conclusion for every
pair of iterates of $\mu$-almost every $(x,y)$.

It remains to prove \eqref{eq:round}. Fix $j\ne0$ and take a pair for
which both tree lines in $T$ lie in single columns and the tree line
determined by $\gamma_H$ in $T^*$ meets at most two consecutive fine
columns. We want one fine tile from which we can read both column
indices. As shown above, at least one of the two induced maps sends
the entire tree line in $T^*$ into the column of the corresponding
tree line in $T$. For this map, every vertex of the tree line in $T^*$
therefore gives the correct column index. For the other map, choose a
vertex whose image lies on the corresponding tree line in $T$. Such a
vertex exists because the image contains that tree line and each edge
maps to an edge or a vertex. The fine tile at the chosen vertex thus
gives both indices. Let $u$ be the first coordinate of a point in the
interior of its projection to the plane. The two indices, before and
after translation by $-(j\alpha,0)$, are $\lfloor u\rfloor$ and
$\lfloor u-j\alpha\rfloor$, respectively. Subtracting the second from
the first gives $\ell$ or $\ell+1$, since $j\alpha=\ell+\tau$ with
$0<\tau<1$. Both integers differ from $j\alpha$ by less than one.
Intersecting the full-measure sets over all nonzero $j$ gives
\eqref{eq:round} for every such $j$ at once. The case $j=0$ is immediate.
\end{proof}

\begin{proof}[Proof of Theorem~\ref{thm:main}]
We first put the shift estimate on a single full-measure set,
so that it can be used at all pairs of integer times. The product measure $\mu$ is invariant under $f\times\Id$ and
$\Id\times f$. Thus for each $r,k\in\Z$, the estimate
\eqref{eq:round} holds at $(f^r x,f^k y)$ for $\mu$-almost every
$(x,y)$. Intersecting these full-measure sets over all $r,k$ gives
a single set of full $\mu$-measure on which the estimate holds at
every pair of iterates. For such a pair write
$m_{j,k}=m(\wt x(j),\wt y(k))$.

We want a single real number that controls all these indices.
Shifting both times by the same integer leaves the index unchanged
by \eqref{eq:deck}, so $m_{j,k}=m_{0,k-j}$.
To compare $m_{0,r}$ and $m_{0,n}$, keep the second time fixed at $r$.
Since $m_{r-n,r}=m_{0,n}$, it is enough to compare $m_{0,r}$
with $m_{r-n,r}$. These differ only in the first time, which
changes from $0$ to $r-n$. Applying \eqref{eq:round} at
$(x,f^r y)$ with this shift gives
\begin{equation}
 |m_{0,n}-m_{0,r}-(n-r)\alpha|<1 .
 \notag
\end{equation}
Thus any two numbers of the form $m_{0,n}-n\alpha$ differ by less
than one. Let $s$ be their supremum. Every such number lies
between $s-1$ and $s$. Taking $n=k-j$ and using
$m_{j,k}=m_{0,k-j}$ gives, for every $j,k\in\Z$,
\begin{equation}\label{eq:phase}
 m_{j,k}\le s+(k-j)\alpha\le m_{j,k}+1.
\end{equation}

To compare indices for nearby pairs, we first choose their
starting lifts continuously in a single open square. Cut the torus
along a vertical circle at $c$ and a horizontal circle at $d$.
Choose the circles to have measure zero for both $\mu_-$ and $\mu_+$.
This is possible since, in either direction, only countably many
circles have positive measure for either measure. Each point off
the two circles has a unique lift in $(c,c+1)\times(d,d+1)$, and
this lift depends continuously on the point.

\textbf{Claim 1.} There are compact sets $E_-$ and $E_+$ off the
two circles, with $\mu_-(E_-)>3/4$ and $\mu_+(E_+)>3/4$,
such that:
\begin{enumerate}
\item[(i)] Every nonempty relatively open subset of $E_\pm$
has positive $\mu_\pm$-measure.
\item[(ii)] For $x\in E_-$ and $y\in E_+$, let $\sigma_-(x)$
and $\sigma_+(y)$ be their lifts in the chosen square. The
relative path $\gamma(t)=\wt y(t)-\wt x(t)$ from these starting
lifts satisfies \eqref{eq:path} uniformly over all such $x$ and
$y$, in both time directions.
\item[(iii)] For every $x\in E_-$ and every $y\in E_+$, the
tree line $\Lambda(\sigma_-(x),\sigma_+(y))$ lies in a single column.
\end{enumerate}

\begin{proof}[Proof of Claim 1]
Apply Egorov's theorem to the forward and backward vertical
averages for each measure. By inner regularity, there are
compact sets off the two circles, each of measure greater than
$3/4$ for the corresponding measure, on which the respective
limits are uniform in both time directions. Up to removing a
relatively open set of measure zero from each compact set, we
may assume that every nonempty relatively open subset has
positive measure for the corresponding measure. Indeed, the
union of all relatively open null subsets is null by second
countability. Call the remaining compact sets $E_-$ and $E_+$.
This proves (i). The starting lifts lie in a bounded square,
and the displacement between consecutive integer times is
uniformly bounded. The calculation of \eqref{eq:path} therefore
applies uniformly to the two lifted orbits, proving (ii).

To prove (iii), we first show that a vertex on the tree line for
a fixed pair persists on the tree lines for all nearby pairs in
$E_-\times E_+$.
Fix $x_0\in E_-$ and $y_0\in E_+$, and choose a lift of their
relative path $\gamma$ to $\wt S$. Let $Q$ be a tile whose
corresponding vertex lies on the tree line in $T$ determined by this
lift. Take a small neighbourhood of the chosen
lift of $\gamma(0)$ on which the covering projection is a
homeomorphism onto its image. For nearby pairs, lift the starting
point of the relative path to this neighbourhood.
As in the Borel argument, the lifted relative paths then depend
continuously on the pair on each fixed compact time interval.
By uniform escape, we can choose one time $t_0>0$ for all
$x\in E_-$ and $y\in E_+$. Their relative path is above the
closed row containing the projection of $Q$ for $t\ge t_0$
and below that row for $t\le -t_0$. For the fixed pair, the tiles at
$-t_0$ and $t_0$ have vertices in different components of the tree
after deleting this vertex, which separates the two ends. By continuity at these times, the lifted paths for nearby
pairs give the same two components. If a lifted point lies on a
side, both incident tiles belong to the same component, since neither
is $Q$ and their vertices are adjacent. For $t\ge t_0$ and for
$t\le -t_0$, the lifted paths stay in their respective components
because they never meet $Q$. Their two ends therefore lie in
different components, so the tree line joining them contains the vertex
in $T$ corresponding to $Q$.

We now use (i) to pass from almost every pair to every pair.
If (iii) fails for some pair, choose two tiles in different
columns whose vertices lie on its tree line. Both vertices
persist when $x$ and $y$ vary in sufficiently small relatively
open neighbourhoods in $E_-$ and $E_+$, respectively. By (i),
each neighbourhood has positive measure, so the set of such
pairs has positive $\mu$-measure. This contradicts
Proposition~\ref{prop:round}.
\end{proof}

Choose a $\mu$-typical pair $(x,y)$: we require
\eqref{eq:phase} and the following two limits. As $N\to\infty$,
the proportion of integers $0\le j<N$ with $f^jx\in E_-$
tends to $\mu_-(E_-)$, and the proportion of integers
$0\le k<N$ with $f^ky\in E_+$ tends to $\mu_+(E_+)$.
By Birkhoff's ergodic theorem applied separately to
$\mu_-$ and $\mu_+$, these limits hold for $\mu$-almost every
pair. The estimate \eqref{eq:phase} also holds for
$\mu$-almost every pair, so we can choose one pair satisfying
all three conditions. Fix that pair, the lifts $\wt x,\wt y$,
and the corresponding $s$ for the rest of the proof.

Define two closed sets on $\R/\Z$. Let $K_-$ be the closure of
all $j\alpha$ modulo one with $j\ge0$ and $f^jx\in E_-$.
Let $K_+$ be the closure of all $s+k\alpha$ modulo one with
$k\ge0$ and $f^ky\in E_+$.

\textbf{Claim 2.} The intersection $K_-\cap K_+$ is finite.

\begin{proof}[Proof of Claim 2]
We first partition
$E_-$ and $E_+$ so that the column index is constant for all
pairs from any two fixed pieces. For a pair of points in
$E_-\times E_+$, choose a tile whose vertex lies on its tree line.
The tree lines for all nearby pairs contain the same vertex. Since
each tree line lies in one column by (iii), their column indices
agree. By compactness, there is $\eta>0$ such that moving
each of the two points by less than $\eta$ leaves the index
unchanged. Take finite Borel partitions $(A_i)$ of $E_-$ and
$(B_r)$ of $E_+$ into sets of diameter less than $\eta$.
Let $c_{ir}$ be the value of $m(\sigma_-(z),\sigma_+(w))$
for $z\in A_i$ and $w\in B_r$.

Fix $i,r$. For every $j\ge0$ with $f^jx\in A_i$, let $u_j$
be the first coordinate of the integer vector
$\wt x(j)-\sigma_-(f^jx)$. For every $k\ge0$ with $f^ky\in B_r$,
let $v_k$ be the first coordinate of the integer vector
$\wt y(k)-\sigma_+(f^ky)$. Each difference is an integer vector
because it subtracts two lifts of the same torus point. By \eqref{eq:deck},
$m_{j,k}=c_{ir}+v_k-u_j$. The estimate \eqref{eq:phase}
therefore gives
\begin{equation}\label{eq:cell-phase}
 c_{ir}\le (s+k\alpha-v_k)-(j\alpha-u_j)\le c_{ir}+1 .
\end{equation}
This holds for every pair of return times $j,k$ with
$f^jx\in A_i$ and $f^ky\in B_r$.

Let $P_i$ be the closure in $\R$ of the numbers $j\alpha-u_j$
with $j\ge0$ and $f^jx\in A_i$, and let $Q_r$ be the closure in
$\R$ of the numbers $s+k\alpha-v_k$ with $k\ge0$ and $f^ky\in B_r$.
Discard the empty sets. Fix one return time $k$ to $B_r$. Then \eqref{eq:cell-phase} puts every number $j\alpha-u_j$ used to
define $P_i$ in a single closed interval of length one. Hence
$P_i$ is closed and bounded, so it is compact. Fixing one return
time $j$ to $A_i$ gives compactness of $Q_r$ in the same way.
Passing to the closures in \eqref{eq:cell-phase} gives
$c_{ir}\le q-p\le c_{ir}+1$ for every $p\in P_i$ and $q\in Q_r$.

We now check that the projected sets recover the two sets of
return phases. The images of $P_i$ and $Q_r$ modulo one are compact and hence
closed in $\R/\Z$. By continuity of the projection, each image
is the closure of the corresponding projected return points.
Since $u_j,v_k$ are integers and the partitions are finite,
$K_-$ is the union of the images of the $P_i$, and $K_+$ is the
union of the images of the $Q_r$.
We show that each pair of pieces gives at most two common phases.
For a common point of the images of $P_i$ and $Q_r$, choose
$p\in P_i$ and $q\in Q_r$ representing that point. Then $q-p$ is
an integer. Since it lies in $[c_{ir},c_{ir}+1]$, it must be
$c_{ir}$ or $c_{ir}+1$.

Suppose first that $q-p=c_{ir}$. If there were a point
$p'\in P_i$ with $p'>p$, then $q-p'<q-p=c_{ir}$, contrary
to the lower bound for pairs in $P_i\times Q_r$. Thus
$p=\max P_i$. If there were a point $q'\in Q_r$ with $q'<q$,
then $q'-p<c_{ir}$, again a contradiction. Thus $q=\min Q_r$.
If instead $q-p=c_{ir}+1$, a smaller point of $P_i$ or a
larger point of $Q_r$ would give a difference greater than
$c_{ir}+1$. Thus $p=\min P_i$ and $q=\max Q_r$ in that case.
Each pair of sets therefore gives at most two common points
modulo one, so $K_-\cap K_+$ is finite.
\end{proof}

We finally show that $K_-$ and $K_+$ are too large to have
finite intersection. Let $\lambda$ be the normalised Lebesgue
measure on $\R/\Z$. For any $\varepsilon>0$, cover $K_-$ by a
finite union of arcs of total length at most
$\lambda(K_-)+\varepsilon$. Whenever $f^jx\in E_-$, the
point $j\alpha$ modulo one belongs to that union. By
equidistribution, the proportion of integers $0\le j<N$
for which $j\alpha$ modulo one belongs to the union tends
to its length as $N\to\infty$. Thus
$\mu_-(E_-)\le\lambda(K_-)+\varepsilon$. Letting
$\varepsilon$ tend to zero gives $\mu_-(E_-)\le\lambda(K_-)$.
Using $s+k\alpha$ modulo one in the same way gives
$\mu_+(E_+)\le\lambda(K_+)$. Since the intersection is finite,
$\lambda(K_-)+\lambda(K_+)=\lambda(K_-\cup K_+)\le1$.
But $\mu_-(E_-)+\mu_+(E_+)>1$. This contradiction excludes
\eqref{eq:segment} and proves the theorem.
\end{proof}

\begingroup
\footnotesize
\bibliographystyle{amsplain}
\bibliography{fm}
\endgroup

\end{document}